\documentclass[11pt,reqno]{amsart}
\usepackage[a4paper,textwidth=6.38in,textheight=9.55in,centering]{geometry}
\usepackage{amsmath,amssymb,microtype}
\usepackage{tikz}
\usetikzlibrary{arrows.meta,calc}
\usepackage[hidelinks,bookmarksnumbered]{hyperref}
\newtheorem{theorem}{Theorem}[section]
\newtheorem{lemma}[theorem]{Lemma}
\numberwithin{equation}{section}
\newcommand{\Z}{\mathbb Z}
\newcommand{\R}{\mathbb R}
\newcommand{\C}{\mathbb C}
\newcommand{\D}{\mathcal D}
\newcommand{\M}{\mathcal M}
\newcommand{\T}{\mathcal T}
\newcommand{\rot}{\mathcal R}
\newcommand{\eps}{\varepsilon}
\newcommand{\ii}{\mathrm i}
\newcommand{\midp}[2]{[#1,#2]}
\newcommand{\dd}{\,\mathrm d}

\DeclareMathOperator{\osc}{osc}
\definecolor{ink}{RGB}{29,49,66}
\definecolor{lagoon}{RGB}{0,99,113}
\definecolor{ember}{RGB}{164,66,22}
\tikzset{mesh/.style={draw=ink!64,line width=.52pt},
  leg/.style={draw=lagoon,line width=1.35pt,-{Stealth[length=5.3pt,width=4.4pt]}},
  altleg/.style={draw=ember,line width=1.25pt,dash pattern=on 3.6pt off 2pt,
      -{Stealth[length=5.3pt,width=4.4pt]}},
  dot/.style={circle,fill=ink,inner sep=1.35pt},
  hi/.style={circle,draw=ink,fill=ink,inner sep=2.1pt},
  lo/.style={circle,draw=ink,line width=.88pt,fill=white,inner sep=2.1pt}}
\title[]{Locally Univalent Infinite Hexagonal Circle Packings Are Doyle Spirals or Regular Packings: A New Proof}

\author{Bobo Hua}
\address{School of Mathematical Sciences, LMNS, Fudan University,
Shanghai 200433, China}
\email{bobohua@fudan.edu.cn}
\author{Puchun Zhou}
\address{Mathematical Institute, University of Oxford,
Oxford OX2 6GG, United Kingdom}
\email{puchun.zhou@maths.ox.ac.uk}

\date{}
\begin{document}
\begin{abstract}
By averaging paths over the levels of an
angle increment function, we give a new proof of Doyle's conjecture: all locally univalent Euclidean circle packings of the infinite hexagonal triangulation are Doyle spirals or regular packings, which was proved in our previous work \cite{HZproof}.

\end{abstract}
\maketitle

\section{Introduction}\label{sec:intro}
A circle packing is a family of circles with prescribed tangencies in the plane.
Thurston \cite{thurston1980geometry} proposed using circle packings to approximate
Riemann maps. Rodin and Sullivan \cite{Rodin_Sullivan} proved this conjecture for
hexagonal packings, and He and Schramm \cite{MR1395721,MR1638772}
developed the convergence theory further. Circle packings connect
the combinatorics of planar graphs with conformal geometry and probability, see, e.g., \cite{MR1207210,MR1419007,spielman1996disk,MR1438463,lovasz1999geometric,MR1781842,MR3010812,MR3970273} for applications.

On the plane $\mathbb{C},$ write $$a=1, b=\exp(\pi\ii/3), c=b-a,\ \mathrm{and}\ \D=\{\pm a,\pm b,\pm c\}.$$
The \emph{hexagonal triangulation} $\T$ has vertex set
$\Lambda=\Z a+\Z b$ and edges joining vertices at unit distance.
A Euclidean circle packing of $\T$ assigns to each vertex $i$ a circle
in $\C$ of radius $r_i>0$. Adjacent circles are externally tangent, and
the triangles of centers respect the orientation of the faces. The
packing is \emph{locally univalent} if the six triangles incident to
each vertex have pairwise disjoint interiors. In this definition, disks at nonadjacent
vertices may overlap.

In a Doyle spiral, rescaling any circle to unit radius gives the
same list of neighboring radii
\begin{equation}\label{flower}
  x,\quad y,\quad y/x,\quad 1/x,\quad 1/y,\quad x/y,
  \qquad x,y>0
\end{equation}
in the directions $a,b,c,-a,-b,-c$. Peter Doyle asked whether local
univalence for a circle packing on hexagonal triangulation forces this repetition, which was known as Doyle's conjecture, see \cite{Stephenson_D,MR2963949,Stephenson_intro,bobenko1,circlepattern_square}.

This conjecture was proved in Hua and Zhou \cite{HZproof}. In this paper, we give a simplified proof of the result.
\begin{theorem}[{\cite[Theorem~1.1]{HZproof}}]\label{main}
For every locally univalent Euclidean circle packing of $\T$ there are
$c>0$ and $\alpha,\beta\in\R$ such that
\begin{equation}\label{aff}
 r_{ma+nb}=c\exp(\alpha m+\beta n)\qquad (m,n\in\Z).
\end{equation}
\end{theorem}

The case $\alpha=\beta=0$ gives the regular packing. The other packings
are the Doyle spirals, with $x=e^\alpha$ and $y=e^\beta$ in
\eqref{flower}.

By the Ring Lemma \cite{Rodin_Sullivan}, a packing of $\T$ with
pairwise disjoint disk interiors is regular.
Beardon, Dubejko and Stephenson \cite[Theorem~7]{Stephenson_D} classified
coherent hexagonal packings, in which any two disks coincide or have
disjoint interiors. Bobenko and Hoffmann \cite{bobenko1} proved the
classification for entire conformally symmetric packings. In a related
problem, Schramm \cite{circlepattern_square} constructed entire orthogonal circle
patterns on the square grid outside the exponential family.

For $d\in\D$ write $u_i=\log r_i$ and $h_d(i)=u_{i+d}-u_i,$ where $i$ is a vertex of $\mathcal{T}.$
Hua and Zhou \cite[Theorem~1.6 and Lemma~3.5]{Doyle_spirals} showed that
$h_d$ is harmonic for bounded positive symmetric conductances and
proved the classification when $h_d$ is bounded below in one direction.
Since $x$ in \eqref{flower} can be arbitrarily small, no such
bound follows from the degree alone.


Our proof strategies are follows, compared with \cite{HZproof}:
both proofs use the angle potential $\psi$ on the medial graph and
compare its values at the corners of large lattice hexagons
\cite[Sections~2 and 6.3]{HZproof}. A key step in \cite[Lemma~3.1]{HZproof}
is the construction of a \emph{stream function} $Z$ on the faces of
$\T$, that is, a potential on the dual graph. For an oriented edge $ij$
with left and right faces $f_L,f_R$, the current associated with $h_a$
is $Z(f_L)-Z(f_R)$. The increment $H_a(x)=\psi(x+a)-\psi(x)$ fixes
the additive constant of $Z$. By truncating $Z$ and following the
resulting current, Hua and Zhou obtain a straight ray on which $\psi$
has linear growth with bounded error
\cite[Propositions~4.1, 5.2 and 6.2]{HZproof}.
We work directly with $H=H_a$, without constructing a stream
function. Crossings of a level $\lambda$ of $H$ orient lattice edges
in the direction of increasing $h_a$. Averaging the paths with weight
$2\lambda\dd\lambda$ on positive levels bounds a sum of squared errors
by the decrease of $e^{-h_a/2}$ along the paths, see Section~\ref{sec:key}. If $H_a$ is nonconstant
and positive somewhere, Theorem~\ref{finite} gives signs $\eps_R\in\{-1,1\}$
such that $\psi(x+\eps_R Rb)=\eps_R\pi R+o(R)$ for each fixed
midpoint $x$.
Then in Section~\ref{sec:global} the proof follows from a similar argument as before.

\section{Preliminaries}\label{sec:potential}
\subsection*{Flat radii}
As in \cite[Section~2.1]{HZproof}, give each edge $ij$ length $r_i+r_j$. In the resulting triangle
$f=(i,j,k)$ let $\rho_f$ be the inradius and $\theta_i^f$ the angle
at $i$. We call $r$ \emph{flat} if the angles at every interior
vertex sum to $2\pi$. Heron's formula gives
\begin{equation}\label{angles}
 \rho_f^2=\frac{r_ir_jr_k}{r_i+r_j+r_k},\qquad
 \tan\frac{\theta_i^f}{2}=\frac{\rho_f}{r_i},\qquad
 \theta_i^f\le 2\sqrt{r_j/r_i}.
\end{equation}
Indeed, the tangent length from $i$ to the incircle is $r_i$,
and the first identity gives $\rho_f^2\le r_i r_j$.

In a locally univalent packing the positive angles at a vertex make
an integral number of turns, and disjoint triangle interiors allow
only one. Conversely, flat radii on $\T$ determine a locally univalent
packing up to direct isometry \cite[Section~2.1]{HZproof}.
Indeed, development around each vertex has trivial holonomy, and
the dual cell decomposition is simply connected. For \eqref{aff},
translations preserve similarity, so the six corners at a vertex
comprise the three angles of each of the two face types. Thus
\eqref{aff} is flat. We need only prove that flatness forces $u$
to be affine.

\subsection*{The angle potential}
Let $\midp i j$ denote the midpoint of $ij$ in the lattice. Join the
three midpoints of each face to form the medial graph $\M$, using
the same letter for its vertex set. For a counterclockwise face
$f=(i,j,k)$ define the increments of $\psi$ by
\begin{equation}\label{psi}
 \psi(\midp i k)-\psi(\midp i j)=\theta_i^f-\pi/3 .
\end{equation}
For $d\in\D$ set $H_d(x)=\psi(x+d)-\psi(x)$.

\begin{lemma}[Hua and Zhou {\cite[Section~2.2, Lemma~2.2]{HZproof}}]\label{basic}
For flat radii on $\T$, \eqref{psi} defines a real potential, unique
up to an additive constant. It is harmonic for positive symmetric
conductances on $\M$, and
\begin{equation}\label{lip}
                         |H_d(x)|<\pi
       \qquad (x\in\M,\ d\in\D).
\end{equation}
If $H_d$ vanishes identically for some $d\in\D$, then $u$ is affine.
\end{lemma}

In particular, a global extremum of $\psi$ forces constancy by the
maximum principle. If $H_d$ is constant, translating \eqref{psi} by $d$ preserves
every angle. Since $r_j/r_i=\tan(\theta_i^f/2)/\tan(\theta_j^f/2)$,
we get $h_d(i)=h_d(j)$ on every edge. Thus $h_d$ is constant, and
$u$ is affine by \cite[Lemma~2.1]{HZproof}.

\subsection*{Finite patches}
For $o\in\Lambda$ let $B_N(o)$ be the subcomplex induced by
$v=o+ma+nb$ with $\max(|m|,|n|)\le N$. We write
$\partial B_N(o)$ for the vertices where equality holds.
We need the local parts of Lemma~\ref{basic} on these parallelograms.
Indeed the increments in \eqref{psi} sum to zero around every medial
triangle and every interior medial hexagon. These cells fill all
bounded faces of the medial graph of the patch, so $\psi$ exists there.
For an edge transverse to $d$, the two intervening triangles suffice
for \eqref{lip}, since $H_d$ is a difference of angles
\cite[Lemma~2.2]{HZproof}. For a parallel edge we require the full
star at the vertex shared with its translate by $d$. Then
$|H_d(x)|=|S-\pi|$, where $S$ is the sum of three consecutive
angles. The other three are positive, so $0<S<2\pi$.

\section{Key estimates}\label{sec:key}
To relate the variation of $H_a$ near $o$ to growth along the
$b$-axis through $o$, set
\[
 H=H_a,\qquad h_i=h_a(i),\qquad s_i=e^{-h_i/2},\qquad
 \varphi(v)=\psi(\midp v{v+a}).
\]
Write $t_+=\max(t,0)$ and let $\osc$ denote maximum minus minimum. Define
\begin{align}
 V(o)&=\osc_{j\sim o}\bigl((H(\midp o j))_+^2\bigr),\label{osc}\\
 D_R(o)&=\min_{\eps=\pm1}\bigl\{\pi R-
      \eps\bigl(\varphi(o+\eps Rb)-\varphi(o)\bigr)\bigr\}.
      \label{defect}
\end{align}
Each quantity in braces is positive by \eqref{lip}. It measures the
deficit of the sum of the $R$ forward $b$-increments on one side of $o$.

\begin{theorem}[Finite direction estimate]\label{finite}
Let $N\ge1$ be an integer and let $r$ be flat on $B_{N+3}(o)$.
There is an absolute constant $C$ such that
\begin{equation}\label{finiteeq}
 V(o)\sum_{R=1}^N\frac1R\left(\frac{D_R(o)}R\right)^2
 \le C s_o=C\sqrt{r_o/r_{o+a}}.
\end{equation}
\end{theorem}
We use arrows only in $B_N(o)$. The extra layers contain their
translated faces and the paths used in \eqref{lip}. In particular,
if $H_b(\midp v{v+a})\le\pi-\eta$ at $v=o+nb$ for $-N\le n<N$
and some $\eta>0$, then $D_R(o)\ge\eta R$ for $R\le N$. Hence
\begin{equation}\label{rate}
 V(o)\le \frac{C s_o}{\eta^2\log(N+1)} .
\end{equation}
The same estimate holds in each rotated coordinate system.

\subsection{Level paths}\label{sec:levels}
Fix the patch of Theorem~\ref{finite}. Without loss of generality, we assume $V(o)>0$. Put $H_{ij}=H(\midp i j)$ and
\[
 I=\left(\min_{j\sim o}(H_{oj})_+,\,\max_{j\sim o}(H_{oj})_+\right),
 \qquad \dd\mu(\lambda)=2\lambda\dd\lambda .
\]
Then $\mu(I)=V(o)$. Write $\chi_\lambda(x)=\mathbf 1_{\{H(x)>\lambda\}}$.
On a medial
edge $xy$, integrating between the two positive parts gives
\[
 \big|(H(x)_+)^2-(H(y)_+)^2\big|=
 \int_0^\infty |\chi_\lambda(x)-\chi_\lambda(y)|\,2\lambda\dd\lambda .
\]

Omit from $I$ the finitely many midpoint values of $H$ in $B_N(o)$.
Extend $H$ affinely over each medial triangle.
If the three values straddle a remaining level
$\lambda$, the level set in the triangle is a segment. Its endpoints
lie on two sides that meet at the exceptional midpoint.

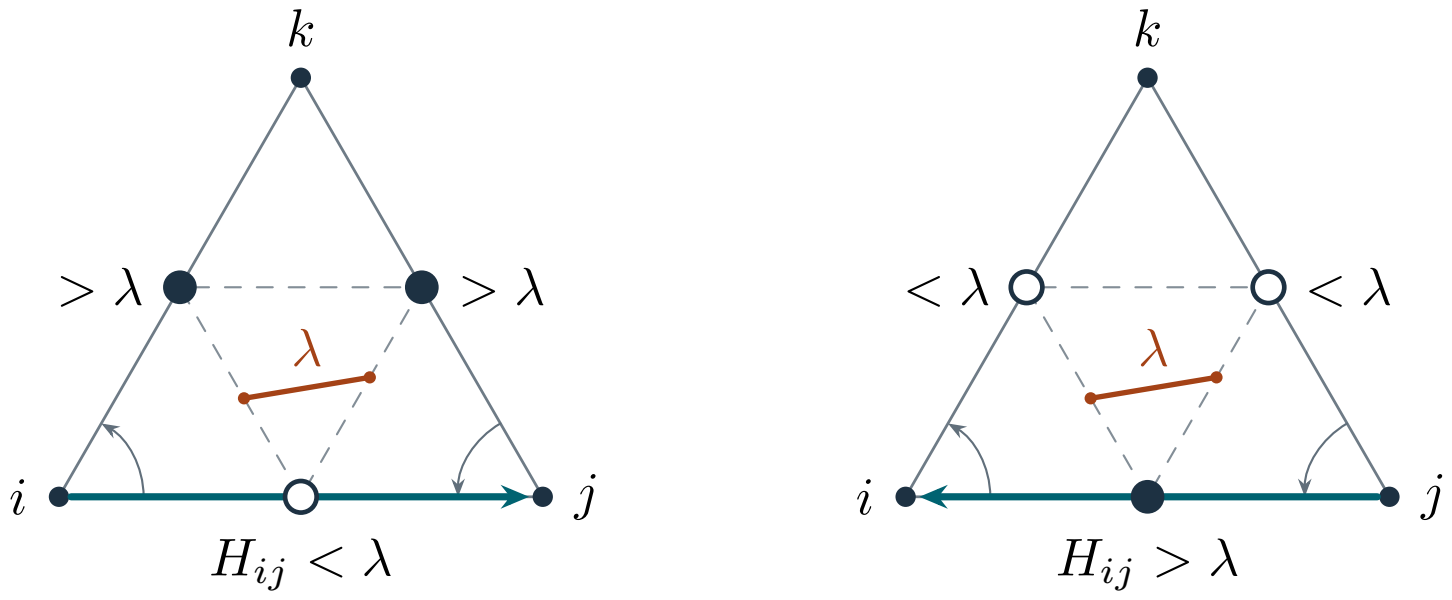
\begin{figure}[htbp]
\centering
\begin{tikzpicture}[font=\small,line cap=round,line join=round]
\foreach \q/\u/\v in {0/lo/hi,1/hi/lo}{
 \begin{scope}[xshift=\q*5.6cm]
 \coordinate (i) at (0,0);\coordinate (j) at (3.2,0);
 \coordinate (k) at (1.6,2.77128);
 \coordinate (p) at ($(i)!.5!(j)$);
 \coordinate (r) at ($(i)!.5!(k)$);
 \coordinate (s) at ($(j)!.5!(k)$);
 \draw[mesh] (i)--(j)--(k)--cycle;
 \draw[ink!55,dashed] (p)--(r)--(s)--cycle;
 \coordinate (h1) at ($(p)!.47!(r)$);
 \coordinate (h2) at ($(p)!.57!(s)$);
 \draw[ember,line width=1pt] (h1)--(h2) node[midway,above=0pt] {$\lambda$};
 \fill[ember] (h1) circle[radius=1.15pt] (h2) circle[radius=1.15pt];
 \node[dot,label=left:$i$] at (i) {};
 \node[dot,label=right:$j$] at (j) {};
 \node[dot,label=above:$k$] at (k) {};
 \draw[ink!70,-{Stealth[length=3.4pt]}] (.56,0) arc(0:60:.56);
 \draw[ink!70,-{Stealth[length=3.4pt]}] (2.92,.48497) arc(120:180:.56);
 \ifnum\q=0
  \draw[leg] (.08,0)--(3.11,0);
  \node[below=4pt] at (p) {$H_{ij}<\lambda$};
  \node[left=3pt] at (r) {$>\lambda$};
  \node[right=3pt] at (s) {$>\lambda$};
 \else
  \draw[leg] (3.12,0)--(.09,0);
  \node[below=4pt] at (p) {$H_{ij}>\lambda$};
  \node[left=3pt] at (r) {$<\lambda$};
  \node[right=3pt] at (s) {$<\lambda$};
 \fi
 \node[\u] at (p) {};\node[\v] at (r) {};\node[\v] at (s) {};
 \end{scope}}
\end{tikzpicture}
\caption{Filled and open midpoints are above and below the level,
respectively. The level segment cuts two sides of the dashed
triangle. The arrow starts at the counterclockwise upward crossing.}\label{fig:arrows}
\end{figure}

Label the face counterclockwise as $(i,j,k)$ so that $H_{ij}$ is the
only value on its side of the level. Draw $i\to j$ if $H_{ij}<\lambda$,
and $j\to i$ if $H_{ij}>\lambda$ (Figure~\ref{fig:arrows}).
A face whose values lie on the same side gives no arrow.

At the corner $i$ of a counterclockwise face $(i,j,k)$ the difference
\[
       \chi_\lambda(\midp i k)-\chi_\lambda(\midp i j)
\]
is $1$ for an outgoing arrow at $i$, $-1$ for an incoming arrow and
zero otherwise. Summing around any interior vertex of $B_N(o)$ gives
zero by telescoping. 
Thus as many arrows enter as leave, counting by faces.
At $o$ the cyclic list of indicators contains both zeros and ones
by the choice of $I$, so at least one arrow leaves $o$.


\subsection{Consistency of the orientation}
Use primes to indicate translation of vertices and faces by $a$.
For counterclockwise $(i,j,k)$, \eqref{psi} gives
\begin{equation}\label{change}
 H_{ik}-H_{ij}=\theta'_i-\theta_i,\qquad
 H_{jk}-H_{ij}=\theta_j-\theta'_j .
\end{equation}
Here $\theta_i=\theta_i^f$ and $\theta'_i=\theta_{i+a}^{f+a}$.

\begin{lemma}[Orientation and corner gaps]\label{gaps}
For an ordered edge $i\to j$ and an incident face $f$, write
$e=(i\to j,f)$ and let $J_e$ be the set of levels in $I$ at which
$f$ gives this arrow. If $J_e\ne\varnothing$, then
\begin{align}
 h_i&<\log(\rho_{f+a}/\rho_f)<h_j,\label{monotone}\\
 |J_e|&\le (1-s_j^2/s_i^2)z_e,\qquad
 z_e=\min\{\theta'_i,\theta_j\} .\label{width}
\end{align}
Here $|J_e|$ denotes ordinary length. Whenever the edge is selected,
its arrow points from the lower to the higher value of $h$, independently
of the face and the level. At a fixed level at most one incident face
can select the edge.
\end{lemma}
\begin{proof}
If $f=(i,j,k)$ is counterclockwise, every level producing $e$ lies
above $H_{ij}$ and below both $H_{ik}$ and $H_{jk}$. For the other
orientation apply \eqref{change} to $(j,i,k)$. The level is then below
$H_{ij}$ and above both other values. In both cases $\theta'_i>\theta_i$,
$\theta'_j<\theta_j$ and
\[
 |J_e|\le\min\{\theta'_i-\theta_i,\ \theta_j-\theta'_j\}.
\]
By \eqref{angles}, $\theta_v^f=F(\log\rho_f-u_v)$ with
$F(t)=2\arctan e^t$. Translation changes the argument at $v$ by
$\log(\rho_{f+a}/\rho_f)-h_v$. Monotonicity of $F$ gives
\eqref{monotone}. Both argument changes have magnitude at most $h_j-h_i$.
Since $(\log F)'=\sin(F)/F\le1$, the smaller angle at each endpoint
is at least $e^{h_i-h_j}=s_j^2/s_i^2$ times the larger. This gives
\eqref{width}.

In particular $i\to j$ requires $h_i<h_j$. The opposite arrow is
therefore impossible at {any} level. For a fixed level, if both
faces selected $ij$, the common value $H_{ij}$ would be exceptional
on the same side of $\lambda$ in both faces. Their counterclockwise
boundary orientations on $ij$ are opposite, so the rule would give
opposite arrows, a contradiction.
\end{proof}

More precisely, for $h_i<h_j$ only the left face of $i\to j$ can
give the arrow when $\lambda>H_{ij}$, and only the right face can
give it when $\lambda<H_{ij}$. If $h_i=h_j$ neither face can select
the edge. We retain the face in $e$ because the angles in $z_e$
depend on it.

\subsection{Choosing paths}
Start at $o$ and take the first outgoing arrow according to a fixed order
at each vertex, independent of $\lambda$. Stop on reaching $\partial B_N(o)$, where the maximum
of the two absolute coordinates is $N$. The crossing count ensures
continuation. By \eqref{monotone} the path never repeats a vertex,
so it reaches the boundary in finitely many steps. Denote it by
$\Gamma_\lambda$. The paths are constant on the intervals between
successive omitted levels. Define
\begin{equation}\label{mass}
 q_e=\mu\{\lambda\in I:e\in\Gamma_\lambda\}.
\end{equation}
Thus $q_e\le\mu(J_e)$, since an available arrow need not lie on
the path from $o$.

\subsection{The local error estimate}\label{sec:local}
A step transverse to $b$ changes the $a$-coordinate by one in
absolute value. Along $b$ we measure the deficit of the forward
increment from $\pi$. To treat both directions of travel, write
\[
 B=A+a,\quad L=A+c,\quad P=A+b=L+a,\quad T=P+a,\quad Q=A-a
\]
and label the underlying edge $AB$, $AL$ or $AP$. Set
\begin{equation}\label{E}
 E_e=\begin{cases}
 1 &\text{on }AB\text{ and }AL,\\
 \pi-H_b(\midp A B)&\text{on }AP.
 \end{cases}
\end{equation}
Thus $0<E_e<2\pi$. On $AP$ the same $E_e$ applies to
$A\to P$ and $P\to A$.

\begin{lemma}\label{local}
Each step $e:i\to j$ of a selected path satisfies, with an absolute constant $C$,
\begin{equation}\label{product}
                       q_e E_e\le C(s_i-s_j).
\end{equation}
\end{lemma}
\begin{proof}
We prove the pointwise bound
\begin{equation}\label{pointwise}
                 \lambda z_e E_e\le C s_i\qquad(\lambda\in J_e).
\end{equation}
Integrating this bound over $J_e$ with respect to ordinary length
and using $q_e\le\int_{J_e}2\lambda\dd\lambda$ and \eqref{width} gives
\[
 q_eE_e\le 2C s_i |J_e|/z_e
 \le 2C s_i(1-s_j^2/s_i^2)\le 4C(s_i-s_j).
\]
By \eqref{angles} the two angles in $z_e$ yield
\begin{equation}\label{ratios}
 z_e\le\min\{\pi,\,2\sqrt{r_i/r_j},\,2\sqrt{r_{j+a}/r_{i+a}}\}.
\end{equation}
On $AB$ and $AP$ use the first square root when leaving $A$ and the
second when entering $A$. On $AL$ exchange their roles. Since
$s_i=\sqrt{r_i/r_{i+a}}$, we obtain
\begin{equation}\label{table}
 \frac{z_e}{2s_i}\le
 \begin{cases}
  1 &\text{on }AB,\\
  \sqrt{r_P/r_A} &\text{on }AL,\\
  \sqrt{r_B/r_P} &\text{on }AP .
 \end{cases}
\end{equation}
For example, on $AL$ the two bounds for $z_e/2$ are
$\sqrt{r_P/r_B}=s_A\sqrt{r_P/r_A}$ for $A\to L$ and
$\sqrt{r_L/r_A}=s_L\sqrt{r_P/r_A}$ for $L\to A$.
The first line of \eqref{table} proves \eqref{pointwise} on $AB$
because $\lambda<\pi$.

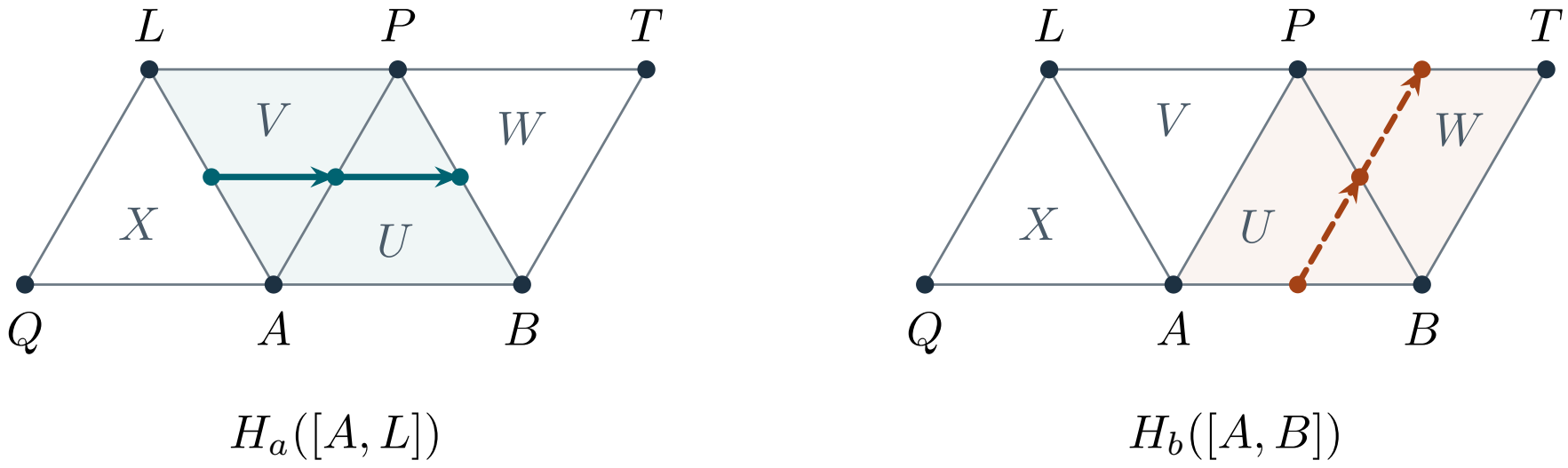
\begin{figure}[htbp]
\centering
\begin{tikzpicture}[font=\small,line join=round,line cap=round]
\foreach \p in {0,1}{
\begin{scope}[xshift=\p*6.70cm,scale=1.85]
\coordinate (A) at (0,0); \coordinate (B) at (1,0);
\coordinate (P) at (.5,.8660254); \coordinate (T) at (1.5,.8660254);
\coordinate (L) at (-.5,.8660254); \coordinate (Q) at (-1,0);
\coordinate (al) at ($(A)!.5!(L)$); \coordinate (ap) at ($(A)!.5!(P)$);
\coordinate (bp) at ($(B)!.5!(P)$); \coordinate (ab) at ($(A)!.5!(B)$);
\coordinate (pt) at ($(P)!.5!(T)$);
\ifnum\p=0
 \fill[lagoon!6] (L)--(A)--(B)--(P)--cycle;
\else
 \fill[ember!6] (A)--(B)--(T)--(P)--cycle;
\fi
\draw[mesh] (Q)--(B)--(T)--(L)--cycle (L)--(A)--(P)--(B);
\foreach \n in {A,B,Q}{\node[dot,label=below:$\n$] at (\n) {};}
\foreach \n in {L,P,T}{\node[dot,label=above:$\n$] at (\n) {};}
\node[ink!80] at (-.54,.245) {$X$};
\node[ink!80] at (0,.665) {$V$};
\ifnum\p=0
 \node[ink!80] at (.49,.178) {$U$};
 \node[ink!80] at (1,.63) {$W$};
\else
 \node[ink!80] at (.34,.235) {$U$};
 \node[ink!80] at (1.15,.625) {$W$};
\fi
\ifnum\p=0
 \draw[leg] (al)--(ap); \draw[leg] (ap)--(bp);
 \foreach \n in {al,ap,bp}{\fill[lagoon] (\n) circle[radius=1pt];}
 \node at (.25,-.61) {$H_a(\midp A L)$};
\else
 \draw[altleg] (ab)--(bp); \draw[altleg] (bp)--(pt);
 \foreach \n in {ab,bp,pt}{\fill[ember] (\n) circle[radius=1pt];}
 \node at (.25,-.61) {$H_b(\midp A B)$};
\fi
\end{scope}}
\end{tikzpicture}
\caption{The paths for \eqref{two} pass through $\midp A P$ and
$\midp B P$, respectively. The two shaded pairs of triangles
give the angles in these identities.}\label{fig:local}
\end{figure}

Let $U=(A,B,P)$, $V=(A,P,L)$, $W=(B,T,P)$ and $X=(A,L,Q)$.
Summing \eqref{psi} along the two paths in Figure~\ref{fig:local}
gives \cite[(2.6)--(2.7)]{HZproof}
\begin{equation}\label{two}
 H_{AL}=\theta_P^U-\theta_A^V,\qquad
 H_b(\midp A B)=\theta_P^W-\theta_B^U .
\end{equation}

\emph{The edge $AL$.}
The arrow comes from $V$ or $X$. A crossing at $A$ puts $\lambda$
between $H_{AL}$ and $H_{AP}$ or between $H_{AL}$ and $H_{AQ}$.
As $V+a=W$ and $X+a=U$ up to cyclic order, \eqref{change} yields
\[
 H_{AP}-H_{AL}=\theta_A^V-\theta_B^W,\qquad
 H_{AQ}-H_{AL}=\theta_B^U-\theta_A^X .
\]
Consequently all three possible midpoint values are at most
$\theta_P^U+\theta_B^U$. Since $s_A\le s_i$ by \eqref{monotone},
\begin{equation}\label{lambda}
 \lambda\le\theta_P^U+\theta_B^U\le 2\sqrt{r_A/r_P}+2s_i.
\end{equation}
Multiply by $z_e$. The middle line of \eqref{table} cancels the
square root, while $z_e\le\pi$ controls the second term. This is
where the factor $\lambda$ in the level measure enters.

\emph{The edge $AP$.}
The second identity in \eqref{two} and the angle sum in $W$ give
\[
 E_e=\theta_B^W+\theta_T^W+\theta_B^U
 \le 2\sqrt{r_P/r_B}+2s_P+2s_A
 \le 2\sqrt{r_P/r_B}+4s_i .
\]
Here $s_i=\max(s_A,s_P)$. The last line of \eqref{table} gives
$z_eE_e\le(4+4\pi)s_i$. Since $\lambda<\pi$, this proves
\eqref{pointwise} in the remaining case.
\end{proof}

\subsection{Averaging over levels and scales}\label{sec:average}
\begin{proof}[Proof of Theorem~\ref{finite}]
We first average over the levels. Put $w_e=q_e E_e$,
with $w_e=0$ for unused steps. Since $E_e\le2\pi$, Lemma~\ref{local}
gives
\begin{align}
 \sum_e w_e^2
 &\le C\sum_{e:i\to j} q_e(s_i-s_j) \notag\\
 &= C\int_I\sum_{e:i\to j\,\mathrm{in}\,\Gamma_\lambda}
                    (s_i-s_j)\dd\mu(\lambda)
 \le C V(o)s_o .\label{energy}
\end{align}
Indeed, each used step occurs just once on its path, and the inner sum
telescopes to $s_o$ minus the positive value of $s$ at the endpoint.
All sums in \eqref{energy} are finite.

For $1\le R\le N$ stop the same path at its first visit to
$\partial B_R(o)$. Let $S_R(\lambda)$ be the sum of $E_e$ over this
prefix, including the step that reaches the boundary. We claim that
\begin{equation}\label{exit}
                   D_R(o)\le 3\pi S_R(\lambda).
\end{equation}
Write $v=o+m(v)a+n(v)b$. For a step $e=(i\to j,f)$ define the
oriented difference $\nabla_e g=g(j)-g(i)$. Then
\begin{equation}\label{diff}
 |\nabla_e m|\le E_e,\qquad
 |\nabla_e\varphi-\pi\nabla_e n|\le2\pi E_e .
\end{equation}
For $A\to P$ the expression inside the second absolute value is
$H_b(\midp A B)-\pi$. For $P\to A$ both terms change sign.
Thus in either direction the absolute value equals $E_e$. For every
other step $E_e=1$, $|\nabla_e m|=1$ and $|\nabla_e n|\le1$, so
\eqref{diff} follows from \eqref{lip}.

If the path first hits the boundary at $v=o+ma+nb$ with $|n|=R$,
summation of \eqref{diff}
gives $|\varphi(v)-\varphi(o)-\pi n|\le2\pi S_R(\lambda)$.
Moving from $v$ to $o+nb$ takes $|m|\le S_R(\lambda)$ steps, each
changing $\varphi$ by at most $\pi$. This proves \eqref{exit}
with $\eps=n/R$ in \eqref{defect}. If $|m|=R$, simply use
$D_R(o)\le2\pi R\le2\pi S_R(\lambda)$.

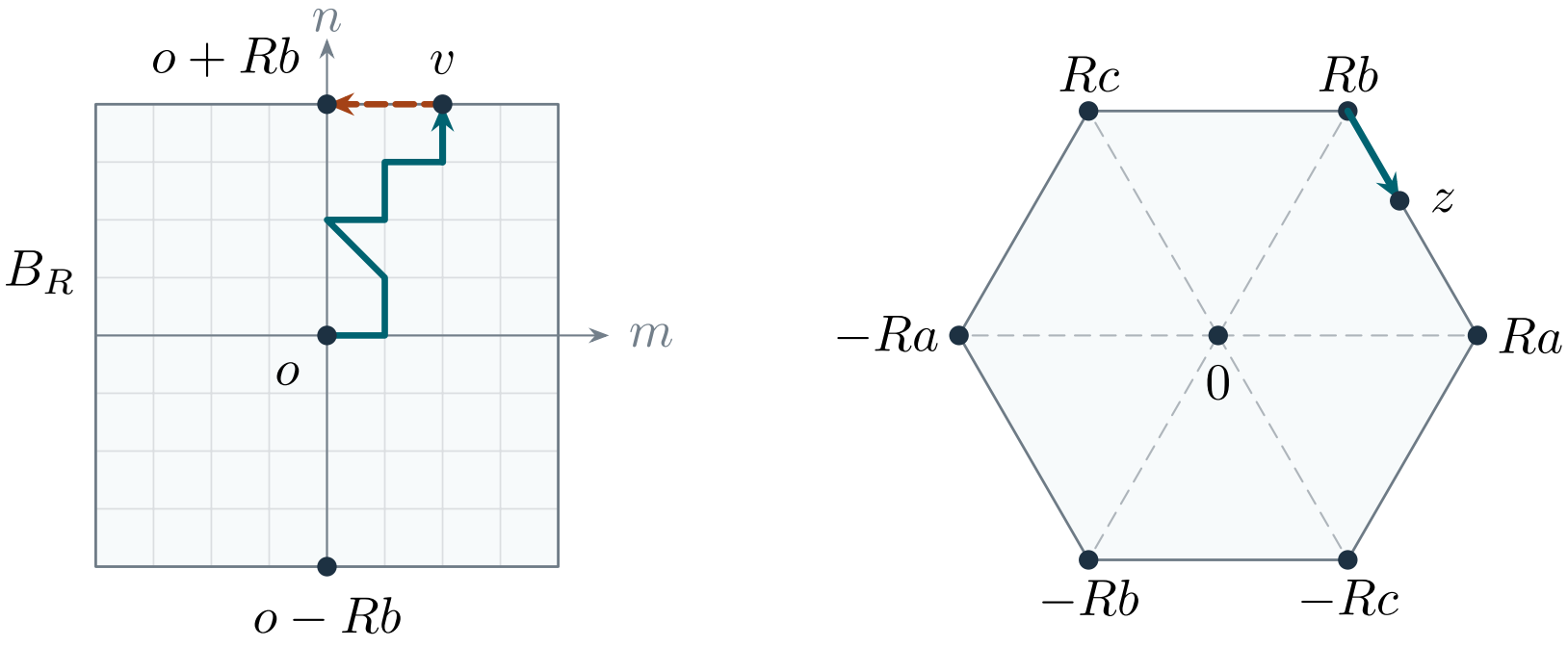
\begin{figure}[htbp]
\centering
\begin{tikzpicture}[font=\small,line join=round,line cap=round]
\begin{scope}[scale=.397]
 \fill[lagoon!3] (-4,-4) rectangle (4,4);
 \draw[step=1,ink!16,line width=.32pt] (-4,-4) grid (4,4);
 \draw[mesh] (-4,-4) rectangle (4,4);
 \draw[ink!62,-{Stealth[length=4pt]}] (-4,0)--(4.88,0) node[right] {$m$};
 \draw[ink!62] (0,-4)--(0,4);
 \draw[ink!62,-{Stealth[length=4pt]}] (0,4)--(0,5.14) node[above,inner sep=1.2pt] {$n$};
 \draw[lagoon,line width=1.25pt] (0,0)--(1,0)--(1,1)--(0,2)--(1,2)--(1,3)--(2,3);
 \draw[leg] (2,3)--(2,4);
 \draw[altleg] (2,4)--(0,4);
 \node[dot,label=below left:$o$] at (0,0) {};
 \node[dot,label=above:$v$] at (2,4) {};
 \node[dot,label=above left:{$o+Rb$}] at (0,4) {};
 \node[dot,label=below:{$o-Rb$}] at (0,-4) {};
 \node[left] at (-4,1.1) {$B_R$};
\end{scope}
\begin{scope}[xshift=6.12cm,scale=1.78]
 \foreach \j in {0,60,...,300}{\coordinate (v\j) at (\j:1);}
 \fill[lagoon!3] (v0)--(v60)--(v120)--(v180)--(v240)--(v300)--cycle;
 \draw[mesh] (v0)--(v60)--(v120)--(v180)--(v240)--(v300)--cycle;
 \foreach \j/\l/\p in {0/a/right,60/b/above,120/c/above,180/{-a}/left,
   240/{-b}/below,300/{-c}/below}{
  \draw[ink!36,densely dashed] (0,0)--(v\j);
  \node[dot] at (v\j) {};
 }
 \node[right] at (v0) {$Ra$}; \node[above] at (v60) {$Rb$};
 \node[above] at (v120) {$Rc$}; \node[left] at (v180) {$-Ra$};
 \node[below] at (v240) {$-Rb$}; \node[below] at (v300) {$-Rc$};
 \node[dot,label=below:$0$] at (0,0) {};
 \coordinate (z) at ($(v60)!.40!(v0)$);
 \draw[leg] (v60)--(z); \node[dot,label=right:$z$] at (z) {};
\end{scope}
\end{tikzpicture}
\caption{Left, the first exit in lattice coordinates $(m,n)$.
The dashed segment returns to the axis. Right, the graph sphere
in the original lattice. A point $z$ on a side is at most $R/2$
steps from a corner.}\label{fig:exit}
\end{figure}

The left side of \eqref{exit} is independent of $\lambda$.
Every step of the prefix starts in $B_{R-1}(o)$. Its mass for the
prefix is at most its mass $q_e$ for the full path, which may return
to $B_{R-1}(o)$ after hitting $\partial B_R(o)$. Thus
\begin{equation}\label{average}
 V(o)D_R(o)\le 3\pi\int_I S_R(\lambda)\dd\mu(\lambda)
 \le 3\pi\sum_{e:i\to j,\,i\in B_{R-1}(o)} w_e .
\end{equation}
To sum this inequality over $R$, group steps by their starting points.
For $k\ge1$ let $\mathcal A_k$ consist of those with
$\max(|m|,|n|)=k-1$ at the start, and put
$b_k^2=\sum_{e\in\mathcal A_k} w_e^2$. There are at most twelve
face and direction choices at each vertex, so
$|\mathcal A_k|\le Ck$ since the shell has one vertex for $k=1$
and $8(k-1)$ otherwise. Cauchy--Schwarz on each shell and then over
the $R$ shells gives
\[
 V(o)^2D_R(o)^2
 \le C\left(\sum_{k=1}^R\sqrt{k}\, b_k\right)^2
 \le C R\sum_{k=1}^R k b_k^2 .
\]
Dividing by $R^3$ and interchanging the two finite sums, we find
\[
 V(o)^2\sum_{R=1}^N\frac{D_R(o)^2}{R^3}
 \le C\sum_{k=1}^N k b_k^2\sum_{R=k}^N R^{-2}
 \le C\sum_e w_e^2\le C V(o)s_o .
\]
Here $k\sum_{R=k}^\infty R^{-2}\le 2$. Division by $V(o)>0$
proves \eqref{finiteeq}.
\end{proof}

\section{Proof of the classification}\label{sec:global}
We now assume that $r$ is flat on $\T$. Let $\rot$ be
counterclockwise rotation by $\pi/3$, so $\rot a=b$.

\begin{lemma}\label{rotation}
Suppose $H_d$ is nonconstant and positive somewhere. For $w=\rot d$
we have $\sup_{\M} H_w=\pi$. There are signs $\eps_R\in\{-1,1\}$
such that, for each fixed $x\in\M$,
\begin{equation}\label{growth}
               \psi(x+\eps_R Rw)=\eps_R\pi R+o(R).
\end{equation}
\end{lemma}
\begin{proof}
It suffices to take $d=a$, since \eqref{psi} is equivariant under
rotations of the lattice. Since $H_a$ is nonconstant and positive somewhere, $(H_a)_+^2$ is
nonconstant. By connectedness two adjacent midpoints have different
values of $(H_a)_+^2$. Their lattice
edges share a vertex $o$, so $V(o)>0$.

Apply Theorem~\ref{finite} at this $o$ for all $N$. The restriction of
$\psi$ to each patch gives the same increments, hence
$\sum_{R\ge1}D_R(o)^2/R^3<\infty$. To pass from this series to a
bound at every radius, put $x_0=\midp o{o+a}$. The two deficits in
\eqref{defect} are
\[
 \sum_{k=0}^{R-1}\bigl(\pi-H_b(x_0+kb)\bigr)
 \quad\text{and}\quad
 \sum_{k=-R}^{-1}\bigl(\pi-H_b(x_0+kb)\bigr).
\]
Each increases with $R$ by \eqref{lip}. Their minimum $D_R(o)$ is
therefore nondecreasing, so
\[
 \frac{D_R(o)^2}{8R^2}\le
 \sum_{k=R}^{2R}\frac{D_k(o)^2}{k^3}\longrightarrow 0.
\]
Taking a minimizing sign gives \eqref{growth} at $x_0$.
The same signs work at $x$ by translating any fixed medial path from
$x_0$ to $x$, since each step has absolute increment at most $2\pi/3$.

For either choice of the minimizing sign, the average of the $R$
forward $b$-increments on the chosen segment is $\pi-D_R(o)/R$.
For the negative sign the segment runs from $x_0-Rb$ to $x_0$.
Together with \eqref{lip} this gives $\sup H_b=\pi$.
\end{proof}

\begin{proof}[Proof of Theorem~\ref{main}]
Suppose that $u$ is not affine. As observed after
Lemma~\ref{basic}, $H_a$ must be nonconstant. Reversing the
direction if necessary gives a nonconstant $H_d$ that is positive
somewhere, since $H_{-d}(x+d)=-H_d(x)$. By Lemma~\ref{rotation} and \eqref{lip},
$H_{\rot d}$ has supremum $\pi$ and never attains it. In particular
it is again nonconstant and positive somewhere. Iterating six times
and fixing a midpoint $x$ gives
\begin{equation}\label{six}
 \psi(x+\eps_d Rd)=\eps_d\pi R+o(R)
 \qquad(d\in\D,\ \eps_d=\eps_d(R)\in\{-1,1\}).
\end{equation}
The error is uniform over the six directions.

We adapt the hexagon comparison in \cite[Section~6.3]{HZproof}
to these radius-dependent signs. For large $R$, opposite directions
have equal signs, since unequal signs would assign opposite leading
terms to the same point. Using the estimate for $-d$ when $\eps_d=-1$
now gives $\psi(x+Rd)=\eps_d\pi R+o(R)$ for every $d$.
Adjacent corners are $R$ steps apart. By \eqref{lip} their values
differ by at most $\pi R$, so all signs agree. This common sign cannot
change between consecutive large radii, since the values at $x+Rd$
and $x+(R+1)d$ differ by less than $\pi$. Denote the eventual sign by
$\sigma$.

The graph distance of $ma+nb$ from zero is
$\max\{|m|,|n|,|m+n|\}$. Each step changes $m,n,m+n$ by at most one.
When $mn\ge0$ use $|m|+|n|$ steps along the two axes. When $mn<0$
take $\min(|m|,|n|)$ steps along $c$ or $-c$ first, leaving just
one coordinate to cover. The sphere of radius $R$ is therefore the lattice
hexagon in Figure~\ref{fig:exit}. Each of its points $v$ lies within
$R/2$ steps of a corner. Thus
\[
                      \sigma\psi(x+v)\ge \pi R/2-o(R).
\]
Translating two fixed medial paths gives the same estimate on the
other two classes of midpoints modulo $\Lambda$. Hence $\sigma\psi$
attains a global minimum. Harmonicity in Lemma~\ref{basic} forces constancy, contradicting \eqref{six}.
\end{proof}

\par\medskip
\noindent\textbf{Acknowledgements.}
B. Hua is supported by NSFC grant no.~12371056. P. Zhou was supported in part by the European Union
(ERC, GeoFEM, 101164551). Views and opinions expressed are however those
of the authors only and do not necessarily reflect those of the European Union or the European Research Council. Neither the European Union nor the granting authority can be held responsible for them.

\par\medskip
\noindent\textbf{Statement of AI Use.}
ChatGPT (OpenAI) was used under the direction of the authors to assist with exploring relevant research topics, English-language editing, and LaTeX formatting. The authors developed the mathematical ideas and results and take full responsibility for the content of the manuscript.


\bibliographystyle{plain}
\bibliography{reference}

\end{document}